\documentclass[12pt]{amsart}

\usepackage[a4paper,margin=3cm]{geometry}
\usepackage{amsmath,amssymb,amsthm,mathtools}
\usepackage{setspace}
\usepackage{xcolor}
\usepackage[
  colorlinks=true,
  linkcolor=blue,
  citecolor=blue,
  urlcolor=blue
]{hyperref}
\usepackage{microtype}

\allowdisplaybreaks
\newtheorem{theorem}{Theorem}[section]
\newtheorem{lemma}[theorem]{Lemma}
\newtheorem{proposition}[theorem]{Proposition}
\newtheorem{corollary}[theorem]{Corollary}
\theoremstyle{definition}

\newtheorem{problem}[theorem]{Problem}
\theoremstyle{remark}

\newcommand{\B}{\mathcal B}
\newcommand{\Bk}{\mathsf B}
\newcommand{\spex}{\operatorname{spex}}
\newcommand{\ex}{\operatorname{ex}}
\newcommand{\F}{\mathcal F}
\newcommand{\norm}[1]{\lVert #1\rVert}

\title[Spectral Problems of Berge Hypergraphs]{Spectral Tur\'an Problems for $3$-Uniform Hypergraphs without Berge-$C_3$ and Berge-$K_{s,t}$}

\author[C.-M. She]{Chuan-Ming She}
\address{School of Mathematics and Physics, Anhui Jianzhu University, Hefei 230601, P. R. China}
\email{shecm@ahjzu.edu.cn}

\author[Y.-Z. Fan]{Yi-Zheng Fan*}
\address{Center for Pure Mathematics, School of Mathematical Sciences, Anhui University, Hefei 230601, P. R. China}
\email{fanyz@ahu.edu.cn}
\thanks{*Supported by National Natural Science Foundation of China (Grant No. 12331012).}

\author[Y.-Y. Tan]{Ying-Ying Tan**}
\address{School of Mathematics and Physics \& Operations Research and Data Science Laboratory, Anhui Jianzhu University, Hefei 230601, P. R. China}
\email{tansusan1@ahjzu.edu.cn}
\thanks{**Corresponding author. Supported by National Natural Science Foundation of China (Grant No. 12371339), Innovation Team of Operation Research and Combinatorial Optimization of Anhui Province (2023AH010020).}



\begin{document}

\begin{abstract}
We study the spectral Tur\'an problem for $n$-vertex $3$-uniform hypergraphs containing neither a Berge-$C_3$ nor a Berge-$K_{s,t}$, where $C_3$ is the $3$-cycle and $K_{s,t}$ is the complete bipartite graph with parts of sizes $s$ and $t$ ($2\le s\le t$).
For $s=2$, we prove that for every fixed $t\ge2$ and all sufficiently large $n$ (and for all $n\ge3$ when $t\in\{2,3\}$), the maximum spectral radius is $(n-2)^{2/3}$, attained uniquely by the book hypergraph whose edges are all triples containing a fixed pair of vertices.
Hence the Tur\'an and spectral Tur\'an problems have different extremal hypergraphs when $s=2$: this book hypergraph has only $n-2$ edges, whereas the maximum number of edges is $\Theta(n^{3/2})$.
For $3\le s\le t$ and $n\ge4$, we show that the maximum spectral radius lies between $3\ex(n,K_{s,t})/(4n)$ and $3\bigl(t-1+\binom{s}{2}\bigr)^{1/s}n^{1-1/s}$, where $\ex(n,K_{s,t})$ denotes the Tur\'an number of $K_{s,t}$.
Consequently, whenever $s\ge3$ and $t>(s-1)!$, the maximum spectral radius is $\Theta(n^{1-1/s})$ and the maximum number of edges is $\Theta(n^{2-1/s})$.
\end{abstract}

\maketitle

\section{Introduction}

Let $r\ge2$ be an integer.
An \emph{$r$-uniform hypergraph}, or simply an \emph{$r$-graph}, is a pair $H=(V,E)$ with a finite vertex set $V$ and edge set $E\subseteq\binom{V}{r}$.
Given a family $\F$ of $r$-graphs, we say that $H$ is \emph{$\F$-free} if no member of $\F$ occurs as a subhypergraph of $H$.
Write $e(H)$ for the number of edges of $H$ and $\rho(H)$ for the spectral radius of its adjacency tensor.
The Tur\'an and spectral Tur\'an problems for $\F$ ask for the maximum number of edges $\ex_r(n,\F)$ and the maximum spectral radius $\spex_r(n,\F)$ over all $n$-vertex $\F$-free $r$-graphs.
An $n$-vertex $\F$-free $r$-graph attaining either maximum is called \emph{extremal} for the corresponding problem.
When $\F=\{F\}$, we omit the braces and write $\ex_r(n,F)$ and $\spex_r(n,F)$.

A family $\F$ is \emph{degenerate} if its Tur\'an density $\pi(\F)=\lim_{n\to\infty}\ex_r(n,\F)/\binom{n}{r}$ vanishes, and \emph{nondegenerate} otherwise.
For nondegenerate families, Keevash, Lenz and Mubayi~\cite[Theorem~1]{KeevashLenzMubayi} gave a criterion for deducing exact spectral Tur\'an results from strong stability in the Tur\'an problem; see also~\cite{LiuNiWangKang,NiLiuKang,ZhengLiFan}.

When $r=2$, we drop the subscript $2$ and recover the corresponding problems for simple graphs; see~\cite{ErdosSimonovits,ErdosStone,Mantel} for classical Tur\'an results and~\cite{CioabaDesaiTaitTrees,CioabaDesaiTaitCycles,Nikiforov2007} for spectral counterparts.
Throughout the paper, $s$ and $t$ denote fixed integers with $2\le s\le t$.
Determining $\ex(n,K_{s,t})$ for the complete bipartite graph $K_{s,t}$ is a classic problem in degenerate extremal graph theory~\cite{FurediSimonovits}.
K\H{o}v\'ari, S\'os and Tur\'an~\cite{KST} showed that
\begin{equation}\label{eq:kst}
\ex(n,K_{s,t})=O(n^{2-1/s}),
\end{equation}
and this exponent is tight when $s=2$~\cite{FurediBipartite} and when $s\ge3$ with $t>(s-1)!$~\cite{AlonRonyaiSzabo}.
For the spectral Tur\'an number, the upper bounds of Babai and Guiduli~\cite{BabaiGuiduli} and Nikiforov~\cite{Nikiforov2010zar}, together with the inequality $\rho(G)\ge 2e(G)/n$, give
\begin{equation}\label{eq:graph-spectral}
\frac{2\ex(n,K_{s,t})}{n}
\le \spex(n,K_{s,t})
\le C n^{1-1/s}
\end{equation}
for a constant $C$ depending only on $s$ and $t$.

Generalizing Berge paths and Berge cycles, Gerbner and Palmer~\cite{GerbnerPalmer} defined a \emph{Berge-$F$} for an arbitrary graph $F$ to be an $r$-graph $B$ with $V(F)\subseteq V(B)$ admitting a bijection $\phi:E(F)\to E(B)$ such that $e\subseteq\phi(e)$ for every $e\in E(F)$.
Let $\B_r(F)$ be the family of all $r$-uniform Berge-$F$ hypergraphs.
In particular, a Berge-$C_3$ consists of three distinct hyperedges containing the pairs $ab$, $bc$ and $ca$ for some three distinct vertices $a,b,c$.

Gerbner and Palmer~\cite[Lemma~2.1]{GerbnerPalmer} observed that selecting a distinct pair from each edge yields $\ex_r(n,\B_r(K_{s,t}))\le\ex(n,K_{s,t})$ whenever $r\ge s+t$.
For $r=3$ and $s=2$, both $\ex_3(n,\B_3(K_{2,t}))$ and $\ex(n,K_{2,t})$ have order $n^{3/2}$~\cite{FurediBipartite,LazebnikVerstraete,PalmerTaitTimmonsWagner}; in fact, the asymptotic formula $\ex_3(n,\B_3(K_{2,t}))\sim (t-1)^{3/2}n^{3/2}/6$ was proved for $t\ge7$ by Gerbner, Methuku and Vizer~\cite{GerbnerMethukuVizer} and extended to $t\ge4$ by Gerbner, Methuku and Palmer~\cite{GerbnerMethukuPalmer}.
By contrast, when $s\ge3$ and $t>(s-1)!$, $\ex_3(n,\B_3(K_{s,t}))$ has order $n^{3-3/s}$~\cite{AlonShikhelman,PalmerTaitTimmonsWagner}, while $\ex(n,K_{s,t})$ has order $n^{2-1/s}$.

In this paper we forbid both Berge-$C_3$ and Berge-$K_{s,t}$ in $3$-graphs and set
\[
\F_{s,t}=\B_3(C_3)\cup\B_3(K_{s,t}).
\]
As we show in Section~\ref{sec:prelim} (Lemma~\ref{lem:representative}), forbidding Berge-$C_3$ allows us to pick one pair from each edge of an $\F_{s,t}$-free $3$-graph $H$ so that the chosen pairs form a $K_{s,t}$-free graph $R$ with $e(R)=e(H)$.
Hence $e(H)\le\ex(n,K_{s,t})$ holds for all $2\le s\le t$.

Recall that a hypergraph is \emph{linear} if any two distinct edges share at most one vertex, i.e., if it contains no Berge-$C_2$.
Counting walks of lengths one and two, She, Fan and Kang~\cite[Theorem~3.7]{SheFanKang} proved that every $n$-vertex linear $\F_{s,t}$-free $3$-graph satisfies $\rho(H)=O(n^{1-1/s})$, matching the exponent in~\eqref{eq:graph-spectral}; further spectral Tur\'an results on linear hypergraphs appear in~\cite{FangGaoChangHou,HouChangCooper}.
For $s=2$, the exponent $1/2$ is best possible among linear $3$-graphs.
Indeed, Cooper and Dutle~\cite[Theorem~3.8]{CooperDutle} showed that the spectral radius of any $n$-vertex $r$-graph $H$ is at least its average degree:
\begin{equation}\label{eq:average-degree}
\rho(H)\ge\frac{r e(H)}{n}.
\end{equation}
On the other hand, adding isolated vertices if needed to the girth-five linear $3$-graphs of Lazebnik and Verstra\"ete~\cite{LazebnikVerstraete} yields $n$-vertex linear $3$-graphs with $\Omega(n^{3/2})$ edges containing neither a Berge-$C_3$ nor a Berge-$C_4$.
Since $C_4\subseteq K_{2,t}$, these $3$-graphs are $\F_{2,t}$-free and have spectral radius $\Omega(n^{1/2})$ by~\eqref{eq:average-degree}.

Without linearity, the maximum spectral radius for $s=2$ jumps from $\Theta(n^{1/2})$ to $\Theta(n^{2/3})$.
Let $\Bk_n^3$ denote the \emph{$3$-book} on $n$ vertices, whose edges are all triples containing a fixed pair of vertices.
We determine $\spex_3(n,\F_{2,t})$ and show that $\Bk_n^3$ is the unique extremal hypergraph.

\begin{theorem}\label{thm:s2}
For every fixed $t\ge2$ and all sufficiently large $n$,
\[
\spex_3(n,\F_{2,t})=(n-2)^{2/3},
\]
and $\Bk_n^3$ is the unique extremal $3$-graph up to isomorphism.
If $t\in\{2,3\}$, both conclusions hold for every $n\ge3$.
\end{theorem}

The proof of Theorem~\ref{thm:s2} analyzes the link graph of a vertex with maximum Perron coordinate via an auxiliary bipartite graph.
Because $\Bk_n^3$ has only $n-2$ edges whereas the Lazebnik--Verstra\"ete construction has $\Omega(n^{3/2})$ edges, the Tur\'an and spectral Tur\'an problems for $\F_{2,t}$ have different extremal hypergraphs for all sufficiently large $n$.

For $s\ge3$, however, dropping linearity does not change the exponent: the $O(n^{1-1/s})$ bound of She, Fan and Kang~\cite{SheFanKang} holds for all $\F_{s,t}$-free $3$-graphs.

\begin{theorem}\label{thm:general}
For $3\le s\le t$ and $n\ge4$,
\[
\frac{3\ex(n,K_{s,t})}{4n}
\le \spex_3(n,\F_{s,t})
\le 3\left(t-1+\binom{s}{2}\right)^{1/s}n^{1-1/s}.
\]
\end{theorem}

To obtain the upper bound in Theorem~\ref{thm:general}, we select from each hyperedge $e$ a pair of codegree one containing a vertex of maximum Perron coordinate in $e$, and then bound the weighted common neighborhoods of $s$-tuples in the resulting $K_{s,t}$-free graph.
When $s\ge3$ and $t>(s-1)!$, Theorem~\ref{thm:general} and Corollary~\ref{cor:lower} yield $\spex_3(n,\F_{s,t})=\Theta(n^{1-1/s})$ and $\ex_3(n,\F_{s,t})=\Theta(n^{2-1/s})$ (Corollary~\ref{cor:norm-graphs}).

In Section~\ref{sec:prelim} we recall basic spectral properties of hypergraphs and study link graphs and codegree-one pairs in Berge-$C_3$-free $3$-graphs.
Section~\ref{sec:constructions} gives the lower-bound constructions from bipartite graphs.
We prove Theorems~\ref{thm:s2} and~\ref{thm:general} in Sections~\ref{sec:s2} and~\ref{sec:general}, and close with an open problem in Section~\ref{sec:question}.

\section{Preliminaries}\label{sec:prelim}

We write $uv$ for the pair $\{u,v\}$ and $uvw$ for the triple $\{u,v,w\}$.
For an $r$-graph $H$ and a vertex $v\in V(H)$, let $E_H(v)$ be the set of edges containing $v$.
The \emph{degree} of $v$ is $d_H(v)=|E_H(v)|$, and the \emph{codegree} of two distinct vertices $u$ and $v$ is $d_H(uv)=|E_H(u)\cap E_H(v)|$.
Two vertices $u,v$ are \emph{adjacent} if $d_H(uv)>0$, and we write $N_H(v)=\bigl(\bigcup_{e\in E_H(v)} e\bigr)\setminus\{v\}$ for the neighborhood of $v$.

\subsection{The spectral radius}

Eigenvalues of tensors were introduced independently by Qi~\cite{Qi} and Lim~\cite{Lim}.
Following Cooper and Dutle~\cite{CooperDutle}, the \emph{adjacency tensor} $\mathcal A(H)=(a_{i_1\cdots i_r})$ of an $r$-graph $H$ on vertex set $\{v_1,\dots,v_n\}$ is defined by
\[
a_{i_1\cdots i_r}=
\begin{cases}
\dfrac{1}{(r-1)!},&\text{if } \{v_{i_1},\dots,v_{i_r}\}\in E(H),\\[4pt]
0,&\text{otherwise}.
\end{cases}
\]
For $x\in\mathbb C^{V(H)}$, $S\subseteq V(H)$ and $p\ge1$, we set
\[
x^S=\prod_{v\in S}x_v,\qquad
\norm{x}_p=\left(\sum_{v\in V(H)}|x_v|^p\right)^{1/p}.
\]
A scalar $\lambda\in\mathbb C$ is an \emph{eigenvalue} of $\mathcal A(H)$ if there is a nonzero vector $x\in\mathbb C^{V(H)}$ satisfying
\begin{equation}\label{eq:eigen}
\lambda x_v^{r-1}=\sum_{e\in E_H(v)}x^{e\setminus\{v\}}
\qquad\text{for each } v\in V(H),
\end{equation}
and the \emph{spectral radius} $\rho(H)$ is the maximum modulus among all eigenvalues of $\mathcal A(H)$.

By the Perron--Frobenius theorem for nonnegative tensors~\cite{ChangPearsonZhang,FriedlandGaubertHan,YangYang}, $\rho(H)$ is an eigenvalue associated with a nonnegative eigenvector $x$, called a \emph{Perron vector} of $H$; if $H$ is connected, then $x$ is strictly positive and unique up to positive scalar multiplication.
Moreover, Qi~\cite[Theorem~2]{QiNonnegative} established the Rayleigh-quotient characterization
\begin{equation}\label{eq:rayleigh}
\rho(H)=r\max_{\substack{x\in\mathbb R_{\ge0}^{V(H)}\\ \norm{x}_r=1}}\sum_{e\in E(H)}x^e,
\end{equation}
and every Perron vector $x$ normalized so that $\norm{x}_r=1$ attains this maximum.

\subsection{Link graphs and pairs of codegree one}

The \emph{link graph} $L_H(y)$ of a vertex $y$ in a $3$-graph $H$ is the graph on $N_H(y)$ with edge set $\{uv:yuv\in E(H)\}$.
Thus $L_H(y)$ has no isolated vertices and satisfies $d_{L_H(y)}(v)=d_H(yv)$ for every $v\in N_H(y)$.

\begin{lemma}\label{lem:link}
Let $H$ be a Berge-$C_3$-free $3$-graph and let $y\in V(H)$.
Every component of $L_H(y)$ is a star.
If $L_H(y)$ has $q_y$ components, then $d_H(y)=|N_H(y)|-q_y$.
\end{lemma}

\begin{proof}
Suppose that some edge $uv$ of $L_H(y)$ has both endpoints of degree at least two.
Pick edges $ua$ and $vb$ of $L_H(y)$ distinct from $uv$.
Then $a\ne v$ and $b\ne u$, so $\{u,a\}\ne\{v,b\}$ even if $a=b$.
Thus $yua$, $yuv$ and $yvb$ are three distinct hyperedges of $H$ containing the pairs $yu$, $uv$ and $vy$, forming a Berge-$C_3$, a contradiction.
Hence every edge of $L_H(y)$ has an endpoint of degree one; since $L_H(y)$ has no isolated vertices, every component is a star with at least one edge.
Summing the edge counts over all $q_y$ components gives $d_H(y)=|N_H(y)|-q_y$.
\end{proof}

From Lemma~\ref{lem:link} we deduce that one vertex of a codegree-one pair may be prescribed arbitrarily in each hyperedge of a Berge-$C_3$-free $3$-graph.
Later we will prescribe a leaf of a link graph in Section~\ref{sec:s2}, and a vertex of maximum Perron coordinate in Section~\ref{sec:general}.

\begin{lemma}\label{lem:representative}
Let $H$ be a Berge-$C_3$-free $3$-graph and fix a vertex $a_e\in e$ for each $e\in E(H)$.
Then for every $e\in E(H)$ there exists $b_e\in e\setminus\{a_e\}$ such that $d_H(a_e b_e)=1$.
The graph $R$ on $V(H)$ with edge set $\{a_e b_e:e\in E(H)\}$ is triangle-free and satisfies $e(R)=e(H)$; moreover, every copy of a graph $F$ in $R$ yields a Berge-$F$ in $H$.
\end{lemma}

\begin{proof}
Fix $e\in E(H)$.
Applying Lemma~\ref{lem:link} to $L_H(a_e)$, we see that the edge $e\setminus\{a_e\}$ has an endpoint $b_e$ of degree one in $L_H(a_e)$, so $d_H(a_e b_e)=1$.
It follows that distinct hyperedges receive distinct pairs, so $e(R)=e(H)$.
Mapping each edge of any copy of $F$ in $R$ to the unique hyperedge of $H$ containing it produces a Berge-$F$ in $H$.
In particular, $R$ is triangle-free.
\end{proof}

\begin{corollary}\label{cor:rep-upper}
For $2\le s\le t$, we have $\ex_3(n,\F_{s,t})\le\ex(n,K_{s,t})$.
In particular, $\ex_3(n,\F_{2,t})=\Theta(n^{3/2})$.
\end{corollary}

\begin{proof}
For any $n$-vertex $\F_{s,t}$-free $3$-graph $H$, the graph $R$ from Lemma~\ref{lem:representative} is $K_{s,t}$-free, so $e(H)=e(R)\le\ex(n,K_{s,t})$.
When $s=2$, the upper bound follows from~\eqref{eq:kst} and the matching lower bound from the Lazebnik--Verstra\"ete construction~\cite{LazebnikVerstraete} noted in the introduction.
\end{proof}

\section{Constructions and lower bounds}\label{sec:constructions}

Conversely, modifying a construction of Gerbner and Palmer~\cite[proof of Theorem~1.6]{GerbnerPalmer}, we build an $\F_{s,t}$-free $3$-graph from any $K_{s,t}$-free bipartite graph without changing the number of edges.

Given a bipartite graph $G$ with vertex classes $X$ and $Y$, replace each $y\in Y$ by a pair $P_y=\{y',y''\}$ of new vertices so that $X$ and all pairs $P_y$ are pairwise disjoint, and define the $3$-graph $H(G)$ by
\[
V(H(G))=X\cup\bigcup_{y\in Y}P_y,\qquad
E(H(G))=\bigl\{\{x\}\cup P_y:xy\in E(G),\ x\in X,\ y\in Y\bigr\}.
\]
Clearly $H(G)$ has $|X|+2|Y|$ vertices and $e(G)$ edges.

\begin{proposition}\label{prop:HG}
If $G$ is a $K_{s,t}$-free bipartite graph, then $H(G)$ is $\F_{s,t}$-free.
\end{proposition}

\begin{proof}
Suppose that $H(G)$ contains a Berge-$F$ with $F=C_3$ or $F=K_{s,t}$.
We first verify that $V(F)$ contains at most one vertex from each pair $P_y$.

Assume to the contrary that both $y'$ and $y''$ lie in $V(F)$ for some $y\in Y$.
They cannot have a common neighbor $z$ in $F$: any such $z$ must belong to $X$, leaving $\{z\}\cup P_y$ as the sole hyperedge containing $zy'$ or $zy''$, so the two edges $zy'$ and $zy''$ cannot be assigned distinct hyperedges.
Since every two vertices of $C_3$ share a neighbor, we must have $F=K_{s,t}$ with $y'$ and $y''$ in opposite parts.
Every other vertex of $F$ is adjacent to $y'$ or $y''$ and therefore lies in $X$.
As $s,t\ge2$, each part of $F$ contains a vertex outside $\{y',y''\}$, giving an edge of $F$ with both endpoints in $X$.
This is impossible because no edge of $H(G)$ meets $X$ in two vertices.

Thus the projection fixing $X$ and sending both $y'$ and $y''$ to $y$ is injective on $V(F)$, and it carries every edge of $F$ to an edge of $G$.
This yields a copy of $F$ in $G$, contradicting that $G$ is bipartite and $K_{s,t}$-free.
\end{proof}

For $G=K_{k,\ell}$ with $|X|=k$ and $|Y|=\ell$, we write $S_{k,\ell}=H(K_{k,\ell})$.
Its edges are all triples $\{x\}\cup P_y$ with $x\in X$ and $y\in Y$; in particular, $\Bk_n^3=S_{n-2,1}$ is the extremal $3$-graph in Theorem~\ref{thm:s2}.

\begin{proposition}\label{prop:basic}
For all integers $k,\ell\ge1$, we have $\rho(S_{k,\ell})=k^{2/3}\ell^{1/3}$.
If $n\ge2s-1$, then $S_{n-2s+2,s-1}$ is $\F_{s,t}$-free and
\[
\spex_3(n,\F_{s,t})\ge (s-1)^{1/3}(n-2s+2)^{2/3}.
\]
\end{proposition}

\begin{proof}
Since $S_{k,\ell}$ is connected, it has a unique positive Perron vector up to positive scaling.
By symmetry, this vector takes a constant value $a>0$ on $X$ and a constant value $b>0$ on $\bigcup_{y\in Y}P_y$.
Writing $\rho=\rho(S_{k,\ell})$, the eigenvector equations~\eqref{eq:eigen} give
\[
\rho a^2=\ell b^2,\qquad \rho b^2=kab,
\]
and eliminating $a$ and $b$ yields $\rho^3=k^2\ell$, so $\rho=k^{2/3}\ell^{1/3}$.

For $n\ge2s-1$, the bipartite graph $K_{n-2s+2,s-1}$ is $K_{s,t}$-free because $K_{s,t}$ is connected and both of its parts have size at least $s>s-1$.
Since $S_{n-2s+2,s-1}$ has $n$ vertices, Proposition~\ref{prop:HG} gives the stated lower bound on $\spex_3(n,\F_{s,t})$.
\end{proof}

To prove the lower bound in Theorem~\ref{thm:general}, we pass to a bipartite subgraph $G$ of an extremal $K_{s,t}$-free graph whose part sizes satisfy $|X|+2|Y|=n$.

\begin{corollary}\label{cor:lower}
For $2\le s\le t$ and $n\ge4$,
\[
\frac14\ex(n,K_{s,t})\le\ex_3(n,\F_{s,t})\le\ex(n,K_{s,t})
\quad\text{and}\quad
\spex_3(n,\F_{s,t})\ge\frac{3\ex(n,K_{s,t})}{4n}.
\]
\end{corollary}

\begin{proof}
Let $G_0$ be an $n$-vertex $K_{s,t}$-free graph with $\ex(n,K_{s,t})$ edges.
Take $b$ to be an integer nearest to $n/4$ and set $a=n-2b$; since $n\ge4$ and $|b-n/4|\le1/2$, we have $a,b\ge1$ and $a+b=n-b<n$.
Choose disjoint subsets $X,Y\subseteq V(G_0)$ of sizes $a$ and $b$ uniformly at random.
Each edge of $G_0$ joins $X$ to $Y$ with probability
\[
\frac{2ab}{n(n-1)}
=\frac{n^2/4-4(b-n/4)^2}{n(n-1)}
\ge\frac{n^2/4-1}{n(n-1)}\ge\frac14,
\]
where the last inequality uses $n\ge4$.
Hence some choice of $X$ and $Y$ induces a bipartite subgraph $G$ of $G_0$ with at least $\ex(n,K_{s,t})/4$ edges.
By Proposition~\ref{prop:HG}, $H(G)$ is an $n$-vertex $\F_{s,t}$-free $3$-graph with $e(G)\ge\ex(n,K_{s,t})/4$ edges, which gives the lower bound on $\ex_3(n,\F_{s,t})$.
The lower bound on $\spex_3(n,\F_{s,t})$ then follows from~\eqref{eq:average-degree}, while the upper bound on $\ex_3(n,\F_{s,t})$ is Corollary~\ref{cor:rep-upper}.
\end{proof}

\section{Proof of Theorem~\ref{thm:s2}}\label{sec:s2}

Proposition~\ref{prop:basic} shows that $\Bk_n^3$ is $\F_{2,t}$-free and has spectral radius $(n-2)^{2/3}$.
To prove Theorem~\ref{thm:s2}, it remains to show that every $n$-vertex $\F_{2,t}$-free $3$-graph $H$ with $\rho(H)\ge(n-2)^{2/3}$ is isomorphic to $\Bk_n^3$ (for all $n\ge3$ when $t\in\{2,3\}$, and for sufficiently large $n$ when $t\ge4$).

\subsection{An auxiliary bipartite graph}

Let $H$ be an $\F_{2,t}$-free $3$-graph and fix $y\in V(H)$.
By Lemma~\ref{lem:link}, every component of $L_H(y)$ is a star with at least one edge.
Fix a center in each star component, choosing either endpoint if the star is a single edge.
Let $W_y$ be the set of leaves in $L_H(y)$ excluding all chosen centers, and set
\[
B_y=V(H)\setminus\bigl(\{y\}\cup N_H(y)\bigr).
\]
For each $w\in W_y$, denote by $c_y(w)$ the center of its star and write $e_y(w)=\{y,c_y(w),w\}$.
Then $|W_y|=d_H(y)$, the map $w\mapsto e_y(w)$ is a bijection from $W_y$ onto $E_H(y)$, and $e_y(w)$ is the unique hyperedge containing $yw$.

Let $\Gamma_y$ be the bipartite graph with parts $W_y$ and $B_y$ in which $w\in W_y$ is joined to $b\in B_y$ if and only if $w$ and $b$ are adjacent in $H$.

\begin{lemma}\label{lem:gamma}
For every $w\in W_y$,
\[
N_H(w)=\{y,c_y(w)\}\cup N_{\Gamma_y}(w).
\]
Moreover, $d_{\Gamma_y}(b)\le t-1$ for every $b\in B_y$.
\end{lemma}

\begin{proof}
Suppose that some $w\in W_y$ has a neighbor $z\in N_H(y)\setminus\{c_y(w)\}$.
Let $f\in E(H)$ contain $wz$ and let $g\in E(H)$ contain $yz$.
Since $e_y(w)$ is the unique hyperedge containing $yw$, we have $y\notin f$; also $g\ne e_y(w)$ because $z\notin e_y(w)$.
Hence $e_y(w)$, $f$ and $g$ are three distinct hyperedges containing the pairs $yw$, $wz$ and $zy$, forming a Berge-$C_3$, a contradiction.
The expression for $N_H(w)$ follows from the definition of $\Gamma_y$.

Since $W_y$ contains no chosen centers, the first part implies that no two vertices of $W_y$ are adjacent in $H$, so no hyperedge meets $W_y$ in two vertices.
If some $b\in B_y$ had $t$ distinct neighbors $w_1,\dots,w_t$ in $\Gamma_y$, then picking a hyperedge $f_i$ containing $bw_i$ for each $i$ would yield $t$ distinct hyperedges, none containing $y$ (as $b\notin N_H(y)$).
Together with $e_y(w_1),\dots,e_y(w_t)$, they would form a Berge-$K_{2,t}$, contradicting that $H$ is $\F_{2,t}$-free.
\end{proof}

We now bound the Perron coordinate at $y$ in terms of those on $B_y$.

\begin{lemma}\label{lem:local}
Let $x$ be a Perron vector of $H$ normalized so that $\max_{v\in V(H)}x_v=1$, and write $\rho=\rho(H)$.
Then for every $y\in V(H)$,
\begin{equation}\label{eq:local}
\rho^3 x_y^4
\le d_H(y)\left(d_H(y)x_y+\sum_{b\in B_y}d_{\Gamma_y}(b)x_b\right).
\end{equation}
\end{lemma}

\begin{proof}
Using~\eqref{eq:eigen} at $y$, the bound $x_{c_y(w)}\le1$ and the Cauchy--Schwarz inequality, we have
\[
\rho^3 x_y^4
=\rho(\rho x_y^2)^2
=\rho\left(\sum_{w\in W_y}x_{c_y(w)}x_w\right)^2
\le d_H(y)\sum_{w\in W_y}\rho x_w^2.
\]
Fix $w\in W_y$.
For each hyperedge $f\in E_H(w)\setminus\{e_y(w)\}$, Lemma~\ref{lem:representative} provides a pair $wb_f\subset f$ of codegree one.
Since both $wy$ and $wc_y(w)$ lie in $e_y(w)$, we have $b_f\notin\{y,c_y(w)\}$, and hence $b_f\in N_{\Gamma_y}(w)$ by Lemma~\ref{lem:gamma}.
Furthermore, the vertices $b_f$ are pairwise distinct as $f$ varies because $d_H(wb_f)=1$.
As every coordinate of $x$ is at most one,~\eqref{eq:eigen} at $w$ gives
\[
\rho x_w^2
=x_y x_{c_y(w)}+\sum_{f\in E_H(w)\setminus\{e_y(w)\}}x^{f\setminus\{w\}}
\le x_y+\sum_{b\in N_{\Gamma_y}(w)}x_b.
\]
Summing over all $w\in W_y$ yields~\eqref{eq:local}.
\end{proof}

\subsection{The extremal \texorpdfstring{$3$}{3}-graph}

\begin{proof}[\textbf{Proof of Theorem~\ref{thm:s2}}]
Let $H$ be an $n$-vertex $\F_{2,t}$-free $3$-graph ($n\ge3$) with $\rho=\rho(H)\ge N^{2/3}$, where $N=n-2$.
Choose a Perron vector $x$ and a vertex $u\in V(H)$ with $x_u=\max_{v\in V(H)}x_v=1$ (note that some coordinates of $x$ may be zero if $H$ is disconnected).

Set $D=d_H(u)$, $B=B_u$ and $\Gamma=\Gamma_u$.
Since $\rho\ge N^{2/3}\ge1$,~\eqref{eq:eigen} at $u$ forces $D\ge1$, so the link graph $L_H(u)$ is nonempty and has $q_u\ge1$ components.
By Lemma~\ref{lem:link},
\[
D+|B|=n-1-q_u\le N,
\]
with equality if and only if $q_u=1$.
Applying~\eqref{eq:local} at $u$ gives
\begin{equation}\label{eq:firstineq}
N^2\le\rho^3\le D\left(D+\sum_{b\in B}d_\Gamma(b)x_b\right).
\end{equation}

We claim that $d_\Gamma(b)x_b\le2$ for every $b\in B$, for all $n\ge3$ if $t\in\{2,3\}$ and for all sufficiently large $n$ if $t\ge4$.
When $t\in\{2,3\}$, this is immediate from Lemma~\ref{lem:gamma} and $x_b\le1$.

Suppose now that $t\ge4$ is fixed; all implicit constants below depend only on $t$.
By Corollary~\ref{cor:rep-upper} and~\eqref{eq:kst}, $e(H)\le\ex(n,K_{2,t})=O(n^{3/2})$.
Since $\rho x_v^2\le d_H(v)$ for every $v\in V(H)$, the Cauchy--Schwarz inequality yields
\[
\left(\sum_{v\in V(H)}x_v\right)^2
\le n\sum_{v\in V(H)}x_v^2
\le\frac{3ne(H)}{\rho}=O(n^{11/6}),
\]
so $\sum_{v\in V(H)}x_v=O(n^{11/12})$.
From Lemma~\ref{lem:gamma} and~\eqref{eq:firstineq}, we obtain
\[
N^2-D^2\le D(t-1)\sum_{b\in B}x_b\le N(t-1)\sum_{v\in V(H)}x_v,
\]
and dividing by $N+D\ge N$ gives $N-D\le(t-1)\sum_{v\in V(H)}x_v=O(n^{11/12})$.

Now fix any $b\in B$.
Since $b$ is nonadjacent to $u$ and has at most $t-1$ neighbors in $W_u$ (by Lemma~\ref{lem:gamma}), its remaining neighbors lie in $V(H)\setminus(\{u,b\}\cup W_u)$, a set of size $n-2-D=N-D$.
Using Lemma~\ref{lem:link}, we find
\[
d_H(b)\le |N_H(b)|\le t-1+N-D=O(n^{11/12}).
\]
Applying~\eqref{eq:local} at $b$ together with $d_{\Gamma_b}(v)\le t-1$ for all $v\in B_b$ then yields
\[
N^2x_b^4
\le d_H(b)\left(d_H(b)+(t-1)\sum_{v\in V(H)}x_v\right)=O(n^{11/6}),
\]
whence $x_b=O(n^{-1/24})$ uniformly over $b\in B$.
Thus $(t-1)x_b\le2$ for all sufficiently large $n$, establishing the claim.

In both cases,~\eqref{eq:firstineq} implies
\[
N^2\le\rho^3\le D(D+2|B|)=(D+|B|)^2-|B|^2\le N^2.
\]
Equality must hold throughout, forcing $B=\varnothing$, $D=N$ and $q_u=1$.
Therefore $N_H(u)=V(H)\setminus\{u\}$, and $L_H(u)$ is a star on $V(H)\setminus\{u\}$.
Let $v$ be its chosen center, so that $W_u=V(H)\setminus\{u,v\}$.
Since $B=\varnothing$, Lemma~\ref{lem:gamma} gives $N_H(w)=\{u,v\}$ for every $w\in W_u$.
Every hyperedge of $H$ has size three and therefore contains at least one vertex $w\in W_u$, which forces the edge to be $uvw$.
As all triples $uvw$ ($w\in W_u$) belong to $E(H)$, we conclude that $H\cong\Bk_n^3$.
\end{proof}

\section{Proof of Theorem~\ref{thm:general}}\label{sec:general}

Corollary~\ref{cor:lower} already gives the lower bound in Theorem~\ref{thm:general}, so it remains to prove the upper bound.
We begin with a weighted neighborhood estimate for $K_{s,t}$-free graphs, which we will apply to the graph $R$ from Lemma~\ref{lem:representative} weighted by a Perron vector of $H$.

\begin{lemma}\label{lem:weighted}
Let $R$ be an $n$-vertex $K_{s,t}$-free graph, where $2\le s\le t$.
Given a nonnegative vector $x\in\mathbb R_{\ge0}^{V(R)}$ with $\norm{x}_3=1$, set $\eta_v=\sum_{u\in N_R(v)}x_u$ for each $v\in V(R)$.
Then
\[
\norm{\eta}_s\le\left(t-1+\binom{s}{2}\right)^{1/s}n^{2/3}.
\]
\end{lemma}

\begin{proof}
Expanding $\eta_v^s$ and interchanging the order of summation gives
\[
\norm{\eta}_s^s
=\sum_{v\in V(R)}\eta_v^s
=\sum_{(u_1,\dots,u_s)\in V(R)^s}
\left|\bigcap_{i=1}^s N_R(u_i)\right|x_{u_1}\cdots x_{u_s}.
\]
Because $R$ is simple and $K_{s,t}$-free, any $s$ distinct vertices of $R$ have at most $t-1$ common neighbors.
Every ordered $s$-tuple with a repeated entry satisfies $u_i=u_j$ for some $1\le i<j\le s$ and has at most $n$ common neighbors; for fixed $i<j$, the sum of $x_{u_1}\cdots x_{u_s}$ over all tuples with $u_i=u_j$ equals $\norm{x}_2^2\norm{x}_1^{s-2}$.
Since all entries of $x$ are nonnegative, summing over the $\binom{s}{2}$ pairs $(i,j)$ yields
\begin{align*}
\norm{\eta}_s^s
&\le (t-1)\norm{x}_1^s+n\binom{s}{2}\norm{x}_2^2\norm{x}_1^{s-2}\\
&\le \left(t-1+\binom{s}{2}\right)n^{2s/3},
\end{align*}
where the second step uses $\norm{x}_1\le n^{2/3}$ and $\norm{x}_2\le n^{1/6}$, both immediate from H\"older's inequality and $\norm{x}_3=1$.
\end{proof}

\begin{proof}[\textbf{Proof of Theorem~\ref{thm:general}}]
Let $H$ be an $n$-vertex $\F_{s,t}$-free $3$-graph and let $x$ be a Perron vector of $H$ with $\norm{x}_3=1$.
In each edge $e\in E(H)$, pick a vertex $a_e\in e$ attaining $\max_{v\in e}x_v$.
By Lemma~\ref{lem:representative}, there exist codegree-one pairs $a_e b_e\subset e$ ($e\in E(H)$) that are pairwise distinct and form a $K_{s,t}$-free graph $R$ on $V(H)$.

Define $\eta$ as in Lemma~\ref{lem:weighted}.
For every $e\in E(H)$, our choice of $a_e$ implies $x^e\le x_{a_e}^2x_{b_e}$, and because the pairs $a_e b_e$ are distinct, the ordered pairs $(a_e,b_e)$ are distinct as well.
Applying~\eqref{eq:rayleigh} and H\"older's inequality, we obtain
\[
\frac{\rho(H)}{3}
=\sum_{e\in E(H)}x^e
\le\sum_{e\in E(H)}x_{a_e}^2x_{b_e}
\le\sum_{v\in V(R)}x_v^2\eta_v
\le\norm{x}_3^2\norm{\eta}_3
=\norm{\eta}_3.
\]
Since $s\ge3$, H\"older's inequality and Lemma~\ref{lem:weighted} give
\[
\rho(H)\le 3\norm{\eta}_3
\le 3n^{1/3-1/s}\norm{\eta}_s
\le 3\left(t-1+\binom{s}{2}\right)^{1/s}n^{1-1/s}.
\]
Combining this with Corollary~\ref{cor:lower} completes the proof.
\end{proof}

Notice that when $s=2$, the same argument with $\norm{\eta}_3\le\norm{\eta}_2$ gives $\rho(H)\le3\sqrt{t}\,n^{2/3}$, recovering the right order of magnitude in Theorem~\ref{thm:s2} but not the extremal hypergraph.

For $s\ge3$, the upper and lower bounds of Theorem~\ref{thm:general} match up to a constant factor whenever $\ex(n,K_{s,t})=\Theta(n^{2-1/s})$, which holds in particular for $t>(s-1)!$.

\begin{corollary}\label{cor:norm-graphs}
For fixed integers $3\le s\le t$ with $t>(s-1)!$,
\[
\spex_3(n,\F_{s,t})=\Theta(n^{1-1/s})
\quad\text{and}\quad
\ex_3(n,\F_{s,t})=\Theta(n^{2-1/s}).
\]
\end{corollary}

\begin{proof}
Combining~\eqref{eq:kst} with the projective norm graph construction of Alon, R\'onyai and Szab\'o~\cite[Theorem~5 and Corollary~6]{AlonRonyaiSzabo} (or Brown's construction~\cite{Brown} when $s=3$) gives $\ex(n,K_{s,t})=\Theta(n^{2-1/s})$ for all $s\ge3$ and $t>(s-1)!$.
The two estimates follow immediately from Theorem~\ref{thm:general} and Corollary~\ref{cor:lower}.
\end{proof}

\section{Concluding remarks}\label{sec:question}

Gy\H{o}ri~\cite{Gyori} proved that every sufficiently large $n$-vertex Berge-$C_3$-free $3$-graph has at most $\lfloor n^2/8\rfloor$ edges.
Once Berge-$K_{s,t}$ is also forbidden, Corollary~\ref{cor:lower} shows that $\ex_3(n,\F_{s,t})=\Theta(\ex(n,K_{s,t}))$, so the maximum average degree has order $\ex(n,K_{s,t})/n$.

When $s=2$, Theorem~\ref{thm:s2} and Corollary~\ref{cor:rep-upper} show that the maximum spectral radius exceeds the maximum average degree by a factor of $\Theta(n^{1/6})$.
For $s\ge3$, on the other hand, we do not know whether any gap in order of magnitude can occur.
Since Corollary~\ref{cor:lower} already gives the lower bound, the question reduces to the following upper bound.

\begin{problem}\label{prob:spectral-comparison}
For fixed integers $3\le s\le t$, is it true that
\[
\spex_3(n,\F_{s,t})=O\!\left(\frac{\ex(n,K_{s,t})}{n}\right)?
\]
\end{problem}

By Theorem~\ref{thm:general}, the answer to Problem~\ref{prob:spectral-comparison} is positive whenever $\ex(n,K_{s,t})=\Theta(n^{2-1/s})$.
Known constructions establish this bound for $t>(s-1)!$~\cite[Corollary~6]{AlonRonyaiSzabo} (in particular for $s=3$ and $t\ge3$, for $s=4$ and $t\ge7$, and for $s=5$ and $t\ge25$), as well as for $t>9^s s^{4s^{2/3}}$ by Bukh's random algebraic construction~\cite[Theorem~1]{Bukh}.

\begingroup
\singlespacing

\endgroup

\end{document}